\documentclass[11pt,onecolumn]{article}
\usepackage{amscd}
\usepackage{times}
\usepackage{amsmath}
\usepackage{amssymb}
\usepackage{xspace}
\usepackage{theorem}
\usepackage{graphicx}
\usepackage{ifpdf}
\usepackage{url,hyperref}
\usepackage{latexsym}
\usepackage{euscript}
\usepackage{xspace}
\usepackage[all]{xy}
\usepackage{color}
\usepackage{makeidx}
\usepackage{tikz}
\long\def\remove#1{}
\newtheorem{theorem}{Theorem}[section] % section
\newtheorem{lemma}[theorem]{Lemma}

\newtheorem{obs}[theorem]{Observation}

\newenvironment{proof}{{\em Proof:}}{\hfill{\hfill\rule{2mm}{2mm}}}

\newcommand {\mm}[1] {\ifmmode{#1}\else{\mbox{\(#1\)}}\fi}

\newcommand{\myproofend}   {\hfill{\hfill\rule{2mm}{2mm}}}

\newcommand{\img}{\operatorname{im}}
\newcommand{\Tor}{\operatorname{Tor}}

\begin{document}

\title{Note on the algebraic topology of a pair $(X,\xi\in H^1(X;\mathbb R))$}

\author{
Dan Burghelea  \thanks{
Department of Mathematics,
The Ohio State University, Columbus, OH 43210, USA.
Email: {\tt burghele@math.ohio-state.edu}}
}
\date{}

\maketitle

\vskip .2in
\begin{abstract}
For a direct system parametrized by $t\in \mathbb R$ one refers to $J$ as the map from the inverse limit to the direct limit of the system.
In this note one considers the systems generated in the $r$-dimensional
homology with coefficients in the field $\kappa$ by a pair $(X, \xi \in H^1(X;\mathbb R))$, where $X$ is a compact ANR, for which the linear map $J$ is a well-defined homotopy invariant of the pair $(X,\xi)$, denoted by $J^\xi_r$, and one calculates it in more familiar terms.
As pointed out in the errata \cite{B2} to \cite{B}, the main result of \cite{B} holds true provided the cohomology class $\xi$ of the TC1-form $\omega$ satisfies the conclusion of Theorem \ref{T1} of this note. %\footnote
%{The author acknowledges CLAUDE's help in improving the manuscript of this Note} 
\end{abstract}

 \hskip .5in The author acknowledges CLAUDE's help in improving the manuscript of this Note

\setcounter{tocdepth}{1}

\vskip .2 in
One fixes a field $\kappa$ and for a space $Y$ one abbreviates $H_r(Y;\kappa)$ to $H_r(Y).$

Let $X$ be a compact ANR, $\xi\in H^1(X;\mathbb R)= \operatorname{Hom}(H_1(X;\mathbb Z), \mathbb R)$ a cohomology class of degree of irrationality $k,$
$\Gamma= \Gamma(\xi)= H_1(X;\mathbb Z)/ \ker \xi$ with $\overline \xi: \Gamma \to \mathbb R$ the induced injective homomorphism, and let $\pi= \pi^\xi: \tilde X \to X$ be the principal (= regular)
covering induced by the homomorphism $H_1(X;\mathbb Z)\to \Gamma.$ Degree of irrationality $k$ means $\Gamma\simeq \mathbb Z^k.$

The covering $\pi= \pi^\xi: \tilde X\to X$ is provided by the free action $\mu= \mu^\xi: \Gamma\times \tilde X \to \tilde X,$ which identifies $\pi$ with the quotient map $\tilde X\to \tilde X/\Gamma= X.$

A tame continuous map\footnote{which implies that $f^{-1}([\alpha, \beta])$ is an ANR for any $\alpha, \beta$ with $-\infty\leq \alpha \leq\beta \leq \infty$}
$f:\tilde X\to \mathbb R$ which satisfies
\begin{equation}\label {E1}
f(\mu(g,\tilde x))= f(\tilde x)+ \overline \xi(g)
\end{equation}
is referred to below as {\it $\Gamma$-equivariant}\footnote{in view of the obvious action $\mu_\Gamma: \Gamma\times\mathbb R\to \mathbb R$ given by $\mu_\Gamma(g, t):= t+\overline \xi (g)$}
and in Section 2.1 of \cite{B} as a TC1-form on the compact space $X.$ Such a map provides an $\mathbb R$-indexed filtration of the space $\tilde X,$ $\{ \tilde X^f_{t}= f^{-1}((-\infty, t])\},$ which, for a fixed
field $\kappa$ and $r\in \mathbb Z_{\geq 0},$ induces the $\mathbb R$-indexed {\it direct system} of $\kappa$-vector spaces
\[ H_r(\tilde X^f_t), \ \ i_{t',t}: H_{r}(\tilde X^f_{t'})\to H_{r}(\tilde X^f_t)\ \text{ for }\  t' <t ,\]
and the $\mathbb R$-indexed filtration of the vector space $H_r(\tilde X),$
\[\mathbb I^f_t(r):=\img(H_r(\tilde X^f_t)\to H_r(\tilde X)),\ \  \mathbb I^f_{t'} (r) \subseteq \mathbb I^f_t(r)\ \text{ for }\  t'<t. \]
Denote
$$\mathbb I^f_{-\infty}(r):= \cap_t\, \mathbb I^f_t(r) \ \text{ and }\  \mathbb I^f_{\infty}(r):= \cup_t\, \mathbb I^f_t(r).$$

Consider the sequence
$$\xymatrix{
{\varprojlim _{t\to -\infty} H_r(\tilde X^f_t)}  \ar@/^2pc/[rrr] ^{J^{\xi,f}_r}\ar[r]^<(.2){i_{-\infty,t'}}& H_r(\tilde X^f_{t'})\ar[r]^{i _{t',t}}&H_r(\tilde X^f_{t})\ar[r]^<(.2){i_{t,\infty}} & \varinjlim_{t\to \infty}H_r(\tilde X^f_t)
}$$
and denote by $$J^{\xi,f}_r : \varprojlim _{t\to -\infty} H_r(\tilde X^f_t)  \to \varinjlim_{t\to \infty} H_r(\tilde X^f_t)$$ the composition of the horizontal arrows.
Consider also the commutative diagram
\begin{equation} \label {D1}
\xymatrix { \varprojlim _{t\to -\infty} H_r(\tilde X^f_t) \ar[d] \ar[r]^{J^{\xi,f}_r} &\varinjlim_{t\to \infty} H_r(\tilde X^f_t)\ar[d]\\
\mathbb I^f_{-\infty}(r) \ar[r]^{\subseteq} &\mathbb I^f_\infty(r) }\end{equation}
derived by passing to the inverse, resp.\ direct, limit in the diagram
$$\xymatrix {H_r(\tilde X^f_{t'})\ar[r]^{i_{t',t}}\ar[d]&H_r(\tilde X^f_t)\ar[d]\\ \mathbb I^f_{t'}(r)\ar[r]^\subseteq &\mathbb I^f_t(r)}$$ with $t'<t,$ and based on the fact that
$\varprojlim_{t\to-\infty} \mathbb I^f_t(r)= \cap_t \mathbb I^f_t(r)$ and $\varinjlim _{t\to\infty} \mathbb I^f_t(r)= \cup_t\mathbb I^f_t(r).$
\vskip .1in

Note that the action $\mu: \Gamma\times \tilde X\to \tilde X$ provides for any $g\in \Gamma$ the isomorphisms $\langle g \rangle : H_r(\tilde X)\to H_r(\tilde X)$ and
$\langle g \rangle : H_r(\tilde X^f_t)\to H_r(\tilde X^f_{t+\overline \xi(g)})$ induced by the homeomorphism $\mu(g, \cdot): \tilde X\to \tilde X,$
which restricts to a homeomorphism
of $\tilde X^f_t$ with $\tilde X^f_{t+\overline \xi(g)}.$ This provides a structure of $\kappa[\Gamma]$-module on $\varprojlim_{t\to-\infty} H_r(\tilde X^f_t),$ $H_r(\tilde X),$ $\mathbb I^f_{-\infty}(r)$ and $\mathbb I^f_\infty(r)$
which makes the arrows of the diagram (\ref{D1}) $\kappa[\Gamma]$-linear.
\vskip .2in
Note that:

-- Since singular homology has compact supports and $f$ is bounded on compact sets, one has
\begin{equation*}
H_r(\tilde X)= \varinjlim _{t\to\infty} H_r(\tilde X^f_t),
\end{equation*}
hence $\mathbb I^f_{\infty}(r)= H_r(\tilde X)$ and the right vertical arrow in the diagram (\ref{D1}) is an isomorphism.

-- If $f_1, f_2$ are two equivariant maps (for the same $\xi$) then, up to canonical isomorphism,
\begin{equation}\label {E3}
J^{\xi, f_1}_r= J^{\xi, f_2}_r
\end{equation}
and the diagrams (\ref{D1}) for $f_1$ and $f_2$ are the same.
Indeed $f_1- f_2= h\cdot\pi$ with $h: X\to \mathbb R$ continuous, which in view of the compactness of $X$ implies the existence of a constant $C>0$ s.t. $|f_1-f_2|<C,$ hence
% CORRECTED (6): the inclusions must alternate between f_1 and f_2
$$\tilde X_t^{f_1} \subseteq  \tilde X^{f_2}_{t+C} \subseteq \tilde X^{f_1}_{t+2C} \subseteq \tilde X^{f_2}_{t+3C}.$$ This justifies dropping $f$ from the notation $J^{\xi,f}_r$ and replacing
$f$ by $\xi$ in the notation $\mathbb I^f_{\pm\infty}(r)$ in what follows, whenever convenient.

\vskip .1in
The main result of this note is the theorem below.
\begin{theorem}\label {T1}
Let $X$ be a compact ANR, $\xi\in H^1(X;\mathbb R)$ and $f:\tilde X\to \mathbb R$ a $\Gamma$-equivariant map. Then for any $r\geq 0$:
\begin{enumerate}
\item The map $J^\xi_r$ is injective.
\item Its image $\img J^\xi_r$ is the torsion submodule $\Tor_{\kappa[\Gamma]} (H_r(\tilde X))$ of $H_r(\tilde X).$
\item In the diagram (\ref{D2}) below all arrows are isomorphisms.
\begin{equation} \label {D2}
\xymatrix { \varprojlim _{t\to -\infty} H_r(\tilde X^f_t) \ar[d]_{\simeq} \ar[r]^{J^{\xi,f}_r}_{\simeq} &\Tor_{\kappa[\Gamma]} (H_r(\tilde X))\ar[d]_{\simeq}\\
\mathbb I^f_{-\infty}(r) \ar[r]^{\simeq} &\Tor_{\kappa[\Gamma]}(\mathbb I^f_\infty(r)) } \end{equation}
\end{enumerate}
\end{theorem}

% CORRECTED (7): the reduction to simplicial complexes needs homotopy invariance, not only (E3)
It suffices to verify the theorem for $X=K$ a finite simplicial complex. Indeed, any compact ANR $X$ is homotopy equivalent to a finite simplicial complex $K.$ A homotopy equivalence $\theta: K\to X$ and a homotopy inverse of it lift to $\Gamma$-equivariant maps between $\tilde K$ (the covering defined by $\theta^*\xi$) and $\tilde X,$ inverse to each other up to $\Gamma$-equivariant homotopy. In view of the compactness of $K$ and $X,$ these maps and homotopies change the values of $f$ and of $f\cdot\tilde \theta$ by at most a constant. Hence, as in the verification of (\ref{E3}), they induce an isomorphism between the diagrams (\ref{D1}) for $(X, f)$ and for $(K, f\cdot \tilde \theta),$ and by (\ref{E3}) one can replace $f\cdot\tilde\theta$ by any other equivariant map on $\tilde K.$

If $K$ is a finite simplicial complex then $\tilde K$ is a simplicial complex, and for any equivariant map $f':\tilde K\to \mathbb R$ the map $f: \tilde K\to \mathbb R$ which takes the same values as $f'$ on the vertices of $\tilde K$ and is linear on each simplex of $\tilde K$ is also
equivariant. An equivariant map on $\tilde K$ which is linear on each simplex is called {\it simplicial equivariant}.

To start the proof under these hypotheses ($K$ a finite simplicial complex, $f$ simplicial equivariant) one needs a few simple observations.
\vskip .2in

$\bullet$ Recall that $\kappa[\Gamma]$ consists of the $\kappa$-valued maps with finite support $p: \Gamma\to \kappa,$ hence of elements of the form $$p=\sum_{i=1}^{N} \lambda_i g_i, \quad \lambda_i\in \kappa\setminus 0, \ g_i\in \Gamma \text{ distinct}.$$

If for such $p\in \kappa[\Gamma]$ one has $\overline \xi (g_i )<0$ for all the elements $g_i,$ one calls $p$ {\it strictly negative}; in particular $p=0$ is strictly negative.

For $p\ne 0$ denote $$m(p):= \max_i \overline \xi(g_i),$$
with the convention $m(0)=-\infty.$ In view of the injectivity of $\overline \xi$ there exists a unique $s\in \{1,2,\dots, N\}$ with $\overline\xi(g_s)=m(p).$ Denote $$\delta(p):=  m(p)- \max \{\overline \xi( g_i)\mid i\ne s\} >0,$$
with $\delta(p)=\infty$ if $N=1.$ Then $q:= 1-\lambda_s^{-1} g_s^{-1}\cdot p$ is strictly negative, which can be recorded as follows.
% CORRECTED (4): the scalar \lambda was missing, and m(q) = -\delta(p), not m(p)-\delta
 \begin{obs}\label {O1}
If $p\in \kappa[\Gamma],$ $p\ne 0,$ there exist a unique $\lambda\in \kappa\setminus 0,$ a unique $g\in \Gamma$ and a unique strictly negative $q\in \kappa[\Gamma]$ s.t. $p=\lambda g\cdot (1-q).$\footnote{Here $1-q\in \kappa[\Gamma]$ abbreviates $1e- q,$ with
$e\in \Gamma$ the neutral element of $\Gamma.$}
Moreover $m(p)= \overline \xi (g)$ and $m(q) = -\delta(p).$ In particular $1-q\neq 0$ for any strictly negative $q.$
\end{obs}
\vskip .2in
$\bullet$ If $X= K$ is a finite simplicial complex with simplexes $\sigma$ then $\tilde K$ is a simplicial complex with simplexes $\tilde \sigma$ s.t. $\pi (\tilde \sigma)=\sigma$ and the
action $\mu$ is simplicial; in particular if $\tilde \sigma$ is a simplex of $\tilde K$ so is the set $\mu(g, \tilde \sigma)$ for any $g\in \Gamma.$

One denotes by $(C_\ast(\tilde K),\partial_\ast)$ the simplicial chain complex of $\tilde K$ with coefficients in $\kappa$ and, given the equivariant function $f:\tilde K\to \mathbb R$ (which satisfies (\ref{E1})), one
assigns a weight $l(c)$ to any simplicial chain $c= \sum _{i=1}^n \lambda_i \tilde \sigma_i, \ \lambda_i\in \kappa,$ as follows.

Consider $\mathcal V(c),$ the set of vertices of all simplexes which appear in $c$ with $\lambda_i\ne 0,$ and define $$l(c)= l^f(c):= \max
\{f(x) \mid x\in \mathcal V(c)\}, \quad l(0):=-\infty.$$ The {\it weight function} $l: C_\ast(\tilde K)\to \mathbb R\cup\{-\infty\}$ has the following properties:
\begin{obs} \label{O2}\

1. $l(\mu(g,c))= l(c)+ \overline \xi(g)$ for $c\in C_\ast(\tilde K)$ and $g\in \Gamma,$

2. $l(c_1 +c_2)\leq \max(l(c_1), l(c_2)),$ in particular
$l(p\cdot c) \leq l(c) + m(p)$ for $p\in \kappa[\Gamma]$ and $c\in C_\ast (\tilde K),$
hence if $p$ is strictly negative and $c\neq 0$ then $l(p\cdot c) < l(c),$

3. $l(\partial c)\leq l(c).$
\end{obs}

$\bullet$ As a consequence of the definitions and of Observation \ref{O2} one has:
\begin{enumerate}
\item $(C^{\leq t}_\ast, \partial _\ast)$ with $C^{\leq t}_\ast:=\{c\in C_\ast(\tilde K) \mid l(c)\leq t\}$ is a subcomplex of $(C_\ast(\tilde K), \partial_\ast).$
\item If $f:\tilde K\to \mathbb R$ is a simplicial equivariant map and $K_t \subset \tilde K$ denotes the simplicial subcomplex of $\tilde K$ consisting of the union of the simplexes $\tilde \sigma$
of $\tilde K$ s.t. $f(x)\leq t$ for any vertex $x$ of $\tilde \sigma,$ then $K_t \subseteq f^{-1}((-\infty, t])= \tilde K_t$ is a deformation retract of the space $\tilde K_t \subseteq \tilde K.$
\item In view of the definition of $K_t$ the simplicial chain complex $(C_\ast (K_t),\partial_\ast)$ is exactly $(C^{\leq t}_\ast, \partial _\ast);$
in particular the direct systems of vector spaces $\{ H_r(K_t), \cdots\},$ $\{ H_r(C^{\leq t}_\ast,\partial_\ast), \cdots\}$ and $\{ H_r(\tilde K_t), \cdots\}$
are the same (resp.\ canonically isomorphic).
\end{enumerate}

For simplicity in writing one abbreviates
$(C_\ast(\tilde K),\partial _\ast)$ and $(C_\ast(K_t),\partial _\ast)$ to $(C,\partial)$ and $(C^{\leq t},\partial ),$ and the components $C_r(\tilde K)$ and $C_r(K_t)$ to $C_r$ and $C_r^{\leq t}.$

% CORRECTED (5): Laurent polynomial ring in k variables, not polynomial ring in 2k variables
$\bullet$ The compactness of $K$ and the interpretation of $\kappa[\Gamma]$ for $\Gamma\simeq \mathbb Z^k$ as the Laurent polynomial ring $\kappa[z_1^{\pm 1}, z_2^{\pm 1}, \dots, z_k^{\pm 1}]$ in $k$ variables\footnote{in view of this interpretation an element $g\in \Gamma$ can be regarded as a monomial in $z_1^{\pm1},\dots, z_k^{\pm 1}$} imply the following lemma, referred to below as {\it the Main Lemma}.

\begin{lemma}\label{L1} (Main Lemma)
Let $K$ be a finite simplicial complex, $\xi \in H^1(K;\mathbb{R})$ of degree of irrationality $k$ (so $\Gamma \cong \mathbb{Z}^k$ and $\kappa[\Gamma]$ is an integral domain), and $f : \tilde{K} \to \mathbb{R}$ a simplicial $\Gamma$-equivariant map. Then there exists a constant $D > 0$ such that for every $r$ and every $b \in C_r(\tilde{K})$ with $c := \partial b$, there exists $b' \in C_r(\tilde{K})$ satisfying $\partial b' = c$ and
\[
l(b') \le l(c) + D.
\]
\end{lemma}

\begin{proof}
Fix a lift $\tilde{\sigma}$ for each simplex $\sigma$ of $K$; then $C_r(\tilde{K})$ is a finitely generated free $\kappa[\Gamma]$-module with base these lifts, and $\kappa[\Gamma] \cong \kappa[z_1^{\pm 1}, \dots, z_k^{\pm 1}]$ is an integral domain with fraction field $F := \operatorname{Frac}(\kappa[\Gamma])$.

Pass to $\hat{C}_r := C_r(\tilde{K}) \otimes_{\kappa[\Gamma]} F$ and $\hat{\partial}_r := \partial_r \otimes_{\kappa[\Gamma]} F$. Choose an $F$-linear map $S_r : \hat{C}_{r-1} \to \hat{C}_r$ such that $\hat{\partial}_r S_r \hat{\partial}_r = \hat{\partial}_r$ (for instance, lift a basis of $\img\hat{\partial}_r$ to $\hat{C}_r$ and extend by zero on a complement of $\img\hat{\partial}_r$). Clearing the finite set of denominators appearing in the matrix of $S_r$ with respect to the chosen bases yields a nonzero element $p' \in \kappa[\Gamma]$ such that $H_r^{(0)} := p' S_r$ restricts to a $\kappa[\Gamma]$-linear map $C_{r-1}(\tilde{K}) \to C_r(\tilde{K})$ with
\[
\partial_r H_r^{(0)} \partial_r = p' \partial_r.
\]
By Observation~\ref{O1}, write $p' = \lambda g(1-q)$ with $\lambda\in\kappa\setminus 0,$ $g \in \Gamma$ and $q \in \kappa[\Gamma]$ strictly negative. Setting $H_r := \lambda^{-1}g^{-1} H_r^{(0)} : C_{r-1}(\tilde{K}) \to C_r(\tilde{K})$, we have
\[
\partial_r H_r \partial_r = (1-q)\partial_r.
\]

Let $D_r > 0$ be such that $l(H_r \tilde\sigma) \le l(\tilde\sigma) + D_r$ for each of the finitely many base elements $\tilde\sigma$ of $C_{r-1}(\tilde{K})$. Then $l(H_r x) \le l(x) + D_r$ for all $x \in C_{r-1}(\tilde{K})$: if $x=\sum \lambda_{i}\, g_{i}\tilde\sigma_i$ with $\lambda_i\neq 0$ and the simplexes $g_i\tilde\sigma_i$ distinct, then $l(x)=\max_i l(g_i\tilde\sigma_i)$ and $H_r$ is $\kappa[\Gamma]$-linear. Set $D := \max_r D_r,$ the maximum being taken over $0\leq r\leq \dim K.$ Choose $\delta>0$ with $m(q)\leq -\delta$; by Observation~\ref{O2}, $l(q x) \le l(x) - \delta$ for all chains $x$.

Now let $b \in C_r(\tilde{K})$ and $c = \partial b$. If $c=0$ take $b'=0.$ Suppose $c\neq 0$ and for each integer $N \ge 1$ define
\[
b_N := \sum_{j=0}^{N-1} q^j H_r c + q^N b \in C_r(\tilde{K}).
\]
First, compute $\partial b_N$ using $\partial H_r c = \partial H_r \partial b = (1-q)\partial b = (1-q)c$ and $\partial(q^j x) = q^j \partial x$:
\[
\partial b_N = \sum_{j=0}^{N-1} q^j (1-q) c + q^N c = (1 - q^N) c + q^N c = c.
\]
Second, bound $l(b_N)$:
\[
l(q^j H_r c) \le l(H_r c) - j\delta \le l(c) + D - j\delta \le l(c) + D, \qquad
l(q^N b) \le l(b) - N\delta.
\]
Choose $N$ large enough that $l(b) - N\delta \le l(c) + D$, and set $b' := b_N$. Then $\partial b' = c$ and $l(b') \le l(c) + D$.
\end{proof}

\vskip .1in
% CORRECTED (3): new lemma; it fills the gap in the proofs of Item 3 and of the inclusion Tor \subseteq im J
\begin{lemma}\label{L2}
Let $K$ and $f$ be as in Lemma \ref{L1}. Then $\img J^\xi_r= \mathbb I^f_{-\infty}(r).$
\end{lemma}
\begin{proof}
The inclusion $\img J^\xi_r\subseteq \mathbb I^f_{-\infty}(r)$ follows from the diagram (\ref{D1}). Conversely, let $x\in \mathbb I^f_{-\infty}(r).$ For any $t$ choose a cycle $z_t\in C_r^{\leq t}$ representing $x$ and denote by $a_t\in H_r(C^{\leq t})$ the class of $z_{t-D}.$ If $t'<t$ then $z_{t'-D}$ and $z_{t-D}$ are both in $C_r^{\leq t-D}$ and are homologous in $C,$ so by Lemma \ref{L1} their difference is the boundary of a chain in $C_{r+1}^{\leq t}.$ Hence $i_{t',t}(a_{t'})= a_t,$ so $a=\{a_t\}\in \varprojlim_{t\to-\infty} H_r(C^{\leq t})$ and $J^\xi_r(a)=x.$
\end{proof}

\vskip .2in
{\bf Proof of Theorem \ref{T1}}
\vskip .1in

1. {\em Proof of} $\boxed{\ker J^\xi_r= 0}$ :
Let $a= \{a_t\}$ with $a_t\in H_r(C^{\leq t}_\ast,\partial_\ast)$ s.t.
\begin{equation}\label{E4}
i_{t',t}(a_{t'})= a_t \ \text{ for } t'<t,
\end{equation}
and suppose $J^\xi_r (a)=0.$ We want to conclude that $a_t=0$ for any $t.$

For each $t$ choose a cycle $z_t\in C_r^{\leq t}$ representing $a_t.$ In view of (\ref{E4}) the cycle $z_{t-D}\in C_r^{\leq t-D}\subseteq C_r^{\leq t}$ also represents $a_t.$
Since $J^\xi_r (a)=0,$ the cycle $z_{t-D}$ is a boundary in $C_\ast,$ hence by the Main Lemma it is the boundary of a chain in $C_{r+1}^{\leq (t-D)+D}= C_{r+1}^{\leq t}.$ Hence $a_t=0,$ and this for any $t,$
hence $a=0.$

\vskip .1in
% CORRECTED (1): this proof replaces the two previous arguments, neither of which was complete
2. {\em Proof of} $\boxed {\img J^\xi_r \subseteq \Tor_{\kappa[\Gamma]} (H_r(\tilde K))}$ :
Let $x\in \img J^\xi_r.$ Then $x\in \mathbb I^f_{-\infty}(r),$ so for any $t\in \mathbb R$ there exists a cycle $z_t\in C_r^{\leq t}$ representing $x.$

Suppose that $x$ is not a torsion element. Then $x\otimes 1\ne 0$ in the $F$-vector space $H_r(\tilde K)\otimes_{\kappa[\Gamma]} F,$ so there exists a $\kappa[\Gamma]$-linear map $\varphi: H_r(\tilde K)\to F$ with $\varphi(x)=1.$ Composing $\varphi$ with the projection of the module of cycles $Z_r\subseteq C_r$ on $H_r(\tilde K)$ one obtains a $\kappa[\Gamma]$-linear map $Z_r\to F,$ which extends to an $F$-linear map $\hat C_r\to F,$ since $Z_r\otimes_{\kappa[\Gamma]} F$ is a subspace of the $F$-vector space $\hat C_r.$ Clearing the denominators of the values of this extension on the finitely many base elements $\tilde \sigma$ of $C_r,$ one obtains a $\kappa[\Gamma]$-linear map $\Psi: C_r\to \kappa[\Gamma]$ and an element $p\in \kappa[\Gamma],$ $p\ne 0,$ s.t. $\Psi(z)= p$ for any cycle $z$ representing $x.$

As in the proof of the Main Lemma, since $C_r$ has a finite base and $\Psi$ is $\kappa[\Gamma]$-linear, there exists a constant $D'$ s.t. $m(\Psi(c))\leq l(c)+ D'$ for any $c\in C_r.$ Then
$$m(p)= m(\Psi(z_t))\leq l(z_t)+ D'\leq t+ D' \ \text{ for any } t\in \mathbb R,$$
which is impossible since $p\neq 0$ and then $m(p)>-\infty.$ Hence $x\in \Tor_{\kappa[\Gamma]}(H_r(\tilde K)).$

\vskip .1in
% CORRECTED (2): the inclusion proved here is Tor \subseteq im J (the heading stated the opposite one)
{\em Proof of} $\boxed {\Tor_{\kappa[\Gamma]}(H_r(\tilde K))\subseteq \img J^\xi_r}$ :
Let $a\in \Tor_{\kappa[\Gamma]}(H_r(\tilde K)).$
Since $a$ is torsion, by Observation \ref{O1} there exists $q\in \kappa[\Gamma]$ strictly negative such that
$(1-q)\cdot a=0$ (the factor $\lambda g$ is invertible in $\kappa[\Gamma]$), which means that
\begin {equation}\label {EE1}
a= q\cdot a= q^N\cdot a \ \text{ for any } N\geq 1.
\end{equation}
If $q=0$ then $a=0.$ If $q\neq 0,$ represent $a$ by a cycle $z$ and let $\alpha := m(q) <0.$
In view of (\ref{EE1}) the cycle $q^N\cdot z$ represents the homology class $a$ for each $N,$ and in view of Observation \ref{O2} it lies in $C_r^{\leq l(z)+N\alpha}.$ Hence $a\in \mathbb I^f_t(r)$ for any $t,$ i.e. $a\in \mathbb I^f_{-\infty}(r),$ and by Lemma \ref{L2} one has $a\in \img J^{\xi}_r.$

\vskip .1in
3. {\em Proof of Item 3} : By the diagram (\ref{D1}) the composition of the left vertical arrow in (\ref{D2}) with the inclusion $\mathbb I^f_{-\infty}(r)\subseteq \mathbb I^f_\infty(r)$ is $J^{\xi}_r,$ once $\mathbb I^f_\infty(r)$ is identified with $H_r(\tilde K);$ all these maps are $\kappa[\Gamma]$-linear.

-- The top arrow is an isomorphism by Items 1 and 2.

-- The right vertical arrow is an isomorphism since $\mathbb I^f_\infty(r)= H_r(\tilde K).$

-- The left vertical arrow is injective since $J^\xi_r$ is injective, and surjective by Lemma \ref{L2}.

-- The bottom arrow is well defined and an isomorphism since, by Lemma \ref{L2} and Item 2, $\mathbb I^f_{-\infty}(r)= \img J^\xi_r= \Tor_{\kappa[\Gamma]}(H_r(\tilde K)).$
\myproofend

\vskip .2in
{\bf Observation.}
For the (tame continuous) equivariant map $f:\tilde X\to \mathbb R$ one can also consider the
$\mathbb R$-indexed filtration of the space $\tilde X,$ $\{ \tilde X^t_f= f^{-1}([t,\infty))\},$ which for $r\in \mathbb Z_{\geq 0}$ induces the $\mathbb R$-indexed {\it direct system} of $\kappa$-vector spaces
\[ H_r(\tilde X_f^t), \ \ i^{t',t}: H_{r}(\tilde X_f^{t'})\to H_{r}(\tilde X_f^t)\ \text{ for }\  t' >t ,\]
and the $\mathbb R$-indexed filtration of the vector space $H_r(\tilde X),$
\[\mathbb I_f^t(r):=\img(H_r(\tilde X_f^t)\to H_r(\tilde X)),\ \  \mathbb I_f^{t'} (r) \subseteq \mathbb I_f^t(r)\ \text{ for }\  t'>t. \]
Denote $$\mathbb I_f^{\infty}(r):= \cap_t\, \mathbb I_f^t(r) \ \text{ and }\  \mathbb I_{f}^{-\infty}(r):= \cup_t\, \mathbb I^t_f(r).$$
A theorem similar to Theorem \ref{T1} holds true once one observes that $\tilde X^t_f= \tilde X ^{-f}_{-t},$ with $-f$ representing $-\xi$ instead of $f$ representing $\xi.$

\end{document}